\documentclass[11pt,a4paper,reqno]{amsart}
\usepackage{amsmath,amssymb,mathtools,mathrsfs}
\usepackage[hmargin=25.5mm,vmargin=24mm]{geometry}
\usepackage{enumitem}
\usepackage[hidelinks]{hyperref}
\allowdisplaybreaks[2]
\numberwithin{equation}{section}
\newcommand{\T}{\mathbb T}
\newcommand{\N}{\mathbb N}
\newcommand{\Hone}{\mathscr H^1}
\newcommand{\dd}{\,\mathrm d}
\newcommand{\norm}[1]{\left\|#1\right\|}
\newcommand{\abs}[1]{\left|#1\right|}
\usepackage[T1]{fontenc}
\usepackage{lmodern}
\newtheorem{theorem}{Theorem}[section]
\newtheorem{lemma}[theorem]{Lemma}
\newtheorem{corollary}[theorem]{Corollary}
\theoremstyle{definition}
\newtheorem{definition}[theorem]{Definition}
\theoremstyle{plain}
\title[Endpoint Hardy inequalities]{Endpoint Hardy inequalities on the infinite torus}
\author{Jiawei Sun}
\address{School of Mathematical Sciences, Dalian University of Technology, Dalian 116024, China}
\email{sunjiawei96@mail.dlut.edu.cn}
\hypersetup{pdftitle={Endpoint Hardy inequalities on the infinite torus},pdfauthor={Jiawei Sun}}
\begin{document}
\begin{abstract}
For a Dirichlet polynomial $f(s)=\sum_{n\ge1}a_n n^{-s}$, Perfekt established a Fejér--Riesz inequality for Dirichlet series in September 2026 and deduced the weak coefficient estimate associated with the multiplicative Hardy inequality
\[
 \left|a_1+\sum_{n\ge2}\frac{a_n}{\sqrt n\log n}\right|
 \lesssim\norm{f}_{\Hone}.
\]
We prove the corresponding strong inequality for the absolute values of the coefficients:
\[
 |a_1|+\sum_{n\ge2}\frac{|a_n|}{\sqrt n\log n}\le C\norm{f}_{\Hone}.
\]
Moreover, let $1<q_1<q_2<\cdots\to\infty$ be a Beurling generalized prime sequence such that $(\log q_i)$ is linearly independent over $\mathbb Q$. Let $Q^+(n)$ denote the largest generalized prime divisor of a generalized integer $n>1$, and put
\[
 E_q(x)=\prod_{q_i\le x}(1-q_i^{-1})^{-1},\qquad x\ge1.
\]
We prove that, for every positive nondecreasing function $A$, the inequality
\[
 \sum_n\frac{|a_n|}{\sqrt n\,A(Q^+(n))}
 \lesssim\norm{f}_{\mathscr H_q^1}
\]
holds for all generalized Dirichlet polynomials $f(s)=\sum_n a_n n^{-s}$ if and only if $A(x)\gtrsim E_q(x)$ for all $x\ge1$.
\end{abstract}
\let\shortauthors\shorttitle
\maketitle

\section{Introduction}
Hardy's classical inequality asserts that every $g\in H^1(\T)$ satisfies
\[
 \sum_{k\ge0}\frac{|\widehat g(k)|}{k+1}\le\pi\norm{g}_{H^1(\T)}.
\]
One proof uses inner--outer factorization to write $g$ as a product of two $H^2(\T)$ functions whose norms multiply to $\norm{g}_{H^1(\T)}$. The inequality then follows from the fact that the Hilbert matrix $((m+n+1)^{-1})_{m,n\ge0}$ has norm $\pi$ on $\ell^2$ (see \cite[\S3.6]{Duren}).

For Dirichlet series, the analogue of the Hilbert matrix is the multiplicative Hilbert matrix
\begin{equation}\label{eq:mult-hilbert}
 \left(\frac{1}{\sqrt{mn}\log(mn)}\right)_{m,n\ge2}.
\end{equation}
By a result of Mulholland \cite{Mulholland}, this matrix also has norm $\pi$ on $\ell^2$ (see also \cite{MultiplicativeHilbert}). The factorization used above fails in the Hardy space $\Hone$ of Dirichlet series \cite{OrtegaSeip}, so the same argument does not yield the corresponding Hardy inequality. Does every Dirichlet polynomial $f(s)=\sum_{n\ge1}a_n n^{-s}$ satisfy
\begin{equation}\label{eq:intro-question}
 |a_1|+\sum_{n\ge2}\frac{|a_n|}{\sqrt n\log n}\lesssim\norm{f}_{\Hone}\,?
\end{equation}

In September 2026, Perfekt \cite[Theorem~1.1]{Perfekt} proved the Fej\'er--Riesz inequality for Dirichlet series
\[
 \int_0^1|f(1/2+t)|\dd t\lesssim\norm{f}_{\Hone},
\]
and deduced the weaker estimate \cite[Eq.~(6)]{Perfekt}
\begin{equation}\label{eq:weak-hardy}
 \abs{a_1+\sum_{n\ge2}\frac{a_n}{\sqrt n\log n}}\lesssim\norm{f}_{\Hone}.
\end{equation}
It follows that \eqref{eq:mult-hilbert} has a bounded symbol \cite[Corollary~1.2]{Perfekt}, answering a question of Brevig, Perfekt, Seip, Siskakis and Vukoti\'c \cite[\S6]{MultiplicativeHilbert}. Perfekt left open whether one can take absolute values term by term in \eqref{eq:weak-hardy} and thus obtain \eqref{eq:intro-question} (see \cite[Eq.~(7)]{Perfekt}).

We answer this question in the affirmative. In fact, the logarithmic factor in the denominator can be taken to depend only on the largest prime factor $P^+(n)$ of $n$. With the convention $P^+(1)=1$, we prove that
\begin{equation}\label{eq:intro-main}
 \sum_{n\ge1}\frac{|a_n|}{\sqrt n\log(1+P^+(n))}\lesssim\norm{f}_{\Hone}.
\end{equation}

For Beurling generalized integers we characterize all positive nondecreasing weights for which an inequality of this kind holds. Let $1<q_1<q_2<\cdots\to\infty$ be a sequence of generalized primes such that the numbers $\log q_i$ are linearly independent over $\mathbb Q$. The generalized integers form the multiplicative semigroup generated by the $q_i$, with the identity $1$ included. Denote the largest generalized prime factor of $n>1$ by $Q^+(n)$ and put $Q^+(1)=1$. Given a nondecreasing function $A:[1,\infty)\to(0,\infty)$, we show that
\[
 \sum_n\frac{|a_n|}{\sqrt n\,A(Q^+(n))}\lesssim\norm{f}_{\mathscr H^1_q}
\]
holds for every generalized Dirichlet polynomial $f(s)=\sum_n a_n n^{-s}$ if and only if
\[
 A(x)\gtrsim\prod_{q_i\le x}(1-q_i^{-1})^{-1},\qquad x\ge1.
\]
Here $\mathscr H^1_q$ denotes the corresponding Hardy space of generalized Dirichlet series. The implicit constants may depend on $(q_i)$ and $A$. See Corollary~\ref{thm:beurling}.

In Section~\ref{sec:prelim} we derive a weighted coefficient inequality from a convolution estimate on the infinite torus. In Section~\ref{sec:weights} we apply this inequality to Beurling generalized integers. The case of the ordinary primes gives \eqref{eq:intro-main} and hence \eqref{eq:intro-question}.

Throughout the paper, $A\lesssim B$ means that $A\le CB$ for some constant $C>0$, and $A\asymp B$ means that $A\lesssim B$ and $B\lesssim A$. Constants are absolute unless otherwise indicated.

\section{Some preliminary estimates}\label{sec:prelim}
Write $\N=\{1,2,\ldots\}$ and $\N_0=\N\cup\{0\}$. The infinite torus $\T^\N=\prod_j\T$ has normalized Haar measure $m$ and dual group $\Gamma=\bigoplus_j\mathbb Z$. A finitely supported $\alpha$ acts by $z^\alpha=\prod_jz_j^{\alpha_j}$. Let $\Gamma_+$ consist of the multi-indices in $\Gamma$ with nonnegative entries. For $0\ne\alpha\in\Gamma_+$, put $h(\alpha)=\max\{j:\alpha_j\ne0\}$. Set $h(0)=0$ and $\Gamma_{+,N}=\{\alpha\in\Gamma_+:h(\alpha)\le N\}$. For every $B\subseteq\N$, we write
\[
 \T^B=\{z\in\T^\N:z_i=1\ (i\notin B)\},\qquad
 \N_0^B=\{\beta\in\N_0^\N:\beta_i=0\ (i\notin B)\}.
\]

\begin{definition}
For $1\le p<\infty$, let $H^p(\T^\N)$ consist of the functions $F\in L^p(\T^\N)$ whose Fourier coefficients $a_\alpha=\widehat F(\alpha)$ vanish off $\Gamma_+$. We use analogous notation on $\T^B$. Averaging in the tail variables and then taking finite-dimensional Fej\'er means gives the density of analytic polynomials.
\end{definition}
\begin{definition}\label{def:bohr}
For $1\le p<\infty$, let $\mathscr H^p$ denote the completion of the Dirichlet polynomials $f(s)=\sum_n a_n n^{-s}$ in the norm
\[
 \|f\|_{\mathscr H^p}^p=\lim_{T\to\infty}\frac1{2T}\int_{-T}^T|f(it)|^p\dd t
 =\int_{\T^\N}\Big|\sum_n a_nz(n)\Big|^p\dd m(z).
\]
Here $z(n)$ is completely multiplicative with $z(p_i)=z_i$ at the $i$th prime. The second equality follows from Kronecker's theorem. Thus the Bohr lift $f\mapsto\sum_n a_nz(n)$ identifies $\mathscr H^p$ isometrically with $H^p(\T^\N)$ \cite[Ch.~11]{Defant}.
\end{definition}
\begin{definition}\label{def:projection}
For $F\in L^1$ and $N\ge0$, let $P_NF$ be the integral of $F$ with respect to normalized Haar measure in the variables $z_{N+1},z_{N+2},\ldots$. Thus $P_0F=\int F\dd m$, and for analytic polynomials $P_NF(z)=F(z_1,\ldots,z_N,0,\ldots)$.
\end{definition}

\begin{theorem}[Helson's inequality, {\cite[Eq.~(2.10)]{Helson}}]
For every finite set $B\subset\N$ and $g\in H^1(\T^B)$,
\begin{equation}\label{eq:helson}
 \sum_{\beta\in\N_0^B}\frac{|\widehat g(\beta)|^2}{\prod_{i\in B}(1+\beta_i)}\le\norm{g}_1^2.
\end{equation}
\end{theorem}
Following Bayart \cite{Bayart}, Helson \cite[\S3]{Helson} derives \eqref{eq:helson} from the one-variable case by iteration and Minkowski's inequality. We group the variables into blocks and set the multiplier of the constant term in each block equal to $1/2$.
\begin{definition}\label{def:conv}
Average the Poisson measures $(1-t^2)|1-tz|^{-2}\dd m(z)$ against $\dd t/\sqrt{-\pi\log t}$ on $(0,1)$. For finite nonempty $B\subset\N$, take the product of these averages over $B$ and subtract half the normalized Haar measure on $\T^B$. Denote the resulting signed measure by $\mu_B$. For an analytic polynomial $g$, put
\[
 (T_Bg)(z)=(g*\mu_B)(z)=\int_{\T^B}g(zw^{-1})\dd\mu_B(w),\qquad z\in\T^\N.
\]
For $\beta\in\N_0^{\N}$, put
\begin{equation}\label{eq:block-weight}
 \lambda_B(\beta)=\prod_{i\in B}(1+\beta_i)^{-1/2}
 -\frac12\prod_{i\in B}\mathbf1_{\{0\}}(\beta_i).
\end{equation}
Since $\int_0^1t^k\dd t/\sqrt{-\pi\log t}=(1+k)^{-1/2}$ for $k\ge0$, we have $\widehat{T_Bg}(\beta)=\widehat\mu_B(\beta)\widehat g(\beta)=\lambda_B(\beta)\widehat g(\beta)$ for $\beta\in\Gamma_+$.
\end{definition}

\begin{lemma}\label{lem:gap}
Write $t_+=\max\{t,0\}$. Let $D,B\subset\N$ be disjoint finite sets with $B\ne\varnothing$. For an analytic polynomial $G$ on $\T^D\times\T^B$, put
\[
 u(z)=\left(\int_{\T^D}|G(x,z)|^2\dd m(x)\right)^{1/4},
 \qquad z\in\T^B .
\]
There is an absolute constant $0<\theta<1$ such that for every $v\ge0$,
\begin{equation}\label{eq:one-block}
 \left(\sqrt{\|T_BG\|_2}-\theta v\right)_+\le\|(u-v)_+\|_2 .
\end{equation}
\end{lemma}
\begin{proof}
\setlength{\jot}{2pt}
\setlength{\abovedisplayskip}{6pt plus 2pt minus 4pt}
\setlength{\belowdisplayskip}{6pt plus 2pt minus 4pt}
For analytic polynomials $g$ on $\T^B$, Plancherel's identity and \eqref{eq:helson}--\eqref{eq:block-weight} give
\begin{equation}\label{eq:zero-mode}
 \|T_Bg\|_2^2+\frac34|\widehat g(0)|^2
 =\sum_{\beta\in\N_0^B}\frac{|\widehat g(\beta)|^2}{\prod_{i\in B}(1+\beta_i)}
 \le\|g\|_1^2.
\end{equation}
By the homogeneity of \eqref{eq:one-block}, we may assume $\|u\|_2=1$. Write $G(x,z)=\sum_\alpha g_\alpha(z)x^\alpha$. By Parseval, $\sum_\alpha|g_\alpha|^2=u^4$. Taking $g_\alpha/u=0$ where $u=0$, we obtain
\[
 \sum_\alpha\|g_\alpha/u\|_2^2=\int u^2\dd m=1,\qquad
 \sum_\alpha\|T_Bg_\alpha\|_2^2=\|T_BG\|_2^2 .
\]
Thus $\|T_Bg_\alpha\|_2\ge\|T_BG\|_2\|g_\alpha/u\|_2$ for some $g_\alpha\ne0$. Set $g=g_\alpha/\|g_\alpha/u\|_2$. By \eqref{eq:zero-mode},
\[
 \|T_BG\|_2\le\|T_Bg\|_2\le\|g\|_1
 \le\|u\|_2\|g/u\|_2=1 .
\]
We claim that for some absolute constant $0<\theta<1$,
\begin{equation}\label{eq:scalar-gap}
 \sqrt{\|T_BG\|_2}\int u\dd m\le\theta .
\end{equation}
Otherwise we can choose $D_n,B_n,G_n$ with corresponding $u_n,g_n$ such that $\|T_{B_n}G_n\|_2\to1$ and $\int u_n\dd m\to1$. Then $\|T_{B_n}g_n\|_2\to1$, $\|g_n\|_1\to1$, and \eqref{eq:zero-mode} gives $\widehat g_n(0)\to0$. Also,
\[
 \|u_n-1\|_2^2=2-2\int u_n\dd m\to0,\qquad
 \bigl\||g_n|/u_n-u_n\bigr\|_2^2=2-2\|g_n\|_1\to0 .
\]
Hence $|g_n|=u_n(|g_n|/u_n)\to1$ in $L^1$. Put $w_n=g_n/|g_n|$, taking $w_n=1$ where $g_n=0$. Then
\[
 \|g_n-w_n\|_1\to0,\qquad
 \left|\int w_n\dd m\right|\le\|g_n-w_n\|_1+|\widehat g_n(0)|\to0.
\]
For $a=1,i$, \eqref{eq:helson} and $|w_n|=1$ give
\[
\begin{aligned}
 \|a+g_n\|_1^2
 &\ge 1+2\operatorname{Re}(\bar a\,\widehat g_n(0))
 +\|T_{B_n}g_n\|_2^2+\tfrac34|\widehat g_n(0)|^2\longrightarrow2,\\
 \|a+w_n\|_1^2
 &\le\|a+w_n\|_2^2
 =2+2\operatorname{Re}\left(\bar a\int w_n\dd m\right)\longrightarrow2.
\end{aligned}
\]
Thus $\|a+w_n\|_1\to\sqrt2$, and hence
\[
 \bigl\||a+w_n|-\sqrt2\bigr\|_2^2
 =\|a+w_n\|_2^2-2\sqrt2\,\|a+w_n\|_1+2\longrightarrow0.
\]
It follows that $2\operatorname{Re}(\bar a w_n)=|a+w_n|^2-2\to0$ in $L^1$ for both choices of $a$, contradicting $|w_n|=1$.

Finally, by \eqref{eq:scalar-gap}, $\|u\|_2=1$ and Cauchy--Schwarz,
\[
 \sqrt{\|T_BG\|_2}-\theta v
 \le \sqrt{\|T_BG\|_2}\int u(u-v)_+\dd m
 \le \|(u-v)_+\|_2 .
\]
Taking positive parts gives \eqref{eq:one-block}.
\end{proof}

\begin{theorem}\label{thm:global}
Let $0<r_i<1$, $r^\alpha=\prod_i r_i^{\alpha_i}$, $E_N=\prod_{i=1}^N(1-r_i^2)^{-1}$ and $E_0=1$. For a positive nondecreasing sequence $(A_N)_{N\ge0}$, the inequality
\begin{equation}\label{eq:global}
 \sum_{\alpha\in\Gamma_+}\frac{r^\alpha|a_\alpha|}{A_{h(\alpha)}}\le C\norm{F}_1,
 \qquad F\in H^1(\T^\N),
\end{equation}
holds for some $C=C(r,A)$ if and only if $M:=\sup_{N\ge0}E_N/A_N<\infty$.
\end{theorem}
\begin{proof}
\setlength{\jot}{2pt}
\setlength{\abovedisplayskip}{6pt plus 2pt minus 4pt}
\setlength{\belowdisplayskip}{6pt plus 2pt minus 4pt}
\textbf{Necessity.} Suppose that \eqref{eq:global} holds. If $F$ depends only on the first $N$ variables and has nonnegative Fourier coefficients, then by monotonicity of $(A_N)$,
\[
 F(r)=\sum_{\alpha\in\Gamma_{+,N}}r^\alpha a_\alpha
 \le A_N\sum_{\alpha\in\Gamma_{+,N}}\frac{r^\alpha a_\alpha}{A_{h(\alpha)}}
 \le CA_N\|F\|_1.
\]
Take the square of the normalized Szeg\H{o} kernel (see \cite{Markovic}),
\[
 F_N(z)=\prod_{i=1}^N\frac{1-r_i^2}{(1-r_i z_i)^2},\qquad N\ge0.
\]
Its Fourier coefficients are nonnegative and $\|F_N\|_1=1$, so $E_N=F_N(r)\le CA_N$.

\noindent\textbf{Sufficiency.} Suppose $M<\infty$. Since $1/A_n\le M/E_n$, density and Fatou's lemma reduce the problem to proving a uniform estimate with $A_n=E_n$ for analytic polynomials $F$ in the first $N$ variables, for arbitrary $N$.

\noindent\emph{Step 1. Group the terms by the last nonzero coordinate.} Partition $\{1,\ldots,N\}$ into the maximal intervals $I_j=\{n_{j-1}+1,\ldots,n_j\}$ on which $\lfloor\log E_i\rfloor$ is constant, where $0=n_0<\cdots<n_J=N$. If $h(\alpha)\in I_j$, then $E_{n_j}<eE_{h(\alpha)}$. Hence
\begin{equation}\label{eq:split}
 \sum_{\alpha\ne0}\frac{r^\alpha|a_\alpha|}{E_{h(\alpha)}}
 \le e\sum_{j=1}^J\frac{1}{E_{n_j}}
       \sum_{\alpha\in\Gamma_{+,n_j}}r^\alpha|a_\alpha|.
\end{equation}

\noindent\emph{Step 2. Group the intervals into blocks and apply H\"older's inequality.} Fix $j$. Group $I_1,\ldots,I_j$ from right to left into blocks $B_{j,1},\ldots,B_{j,d_j}$, taking $s$ intervals in the $s$th block and allowing a shorter last block. Put $L_s=s(s+1)/2$ for $s\ge0$, so $d_j=\min\{s:L_s\ge j\}$. For example, when $j\ge6$,
\[
 \cdots\quad
 \overbrace{I_{j-5}\cup I_{j-4}\cup I_{j-3}}^{B_{j,3}}\quad
 \overbrace{I_{j-2}\cup I_{j-1}}^{B_{j,2}}\quad
 \overbrace{I_j}^{B_{j,1}}.
\]
Put
\[
 \mathcal T_jg=g*\mu_{B_{j,1}}*\cdots*\mu_{B_{j,d_j}}.
\]
Let $B=\{a+1,\ldots,b\}$ run over the blocks. Since $\mathcal T_j$ has multiplier $\prod_B\lambda_B$ and $\prod_B(E_b/E_a)=E_{n_j}$, H\"older's inequality and Plancherel give
\[
 \frac1{E_{n_j}}\sum_{\alpha\in\Gamma_{+,n_j}}r^\alpha|a_\alpha|
 \le\left[\prod_B\left(\frac{E_a^2}{E_b^2}
 \sum_{\beta\in\N_0^B}\frac{r^{2\beta}}{\lambda_B(\beta)^2}\right)\right]^{1/2}
 \|\mathcal T_jP_{n_j}F\|_2 .
\]
By \eqref{eq:block-weight},
\[
 \frac{E_a^2}{E_b^2}\sum_{\beta\in\N_0^B}\frac{r^{2\beta}}{\lambda_B(\beta)^2}
 =\frac{E_a^2}{E_b^2}\left(3+\prod_{i\in B}\sum_{k\ge0}(1+k)r_i^{2k}\right)
 =3\frac{E_a^2}{E_b^2}+1 .
\]
The second equality uses $\sum_{k\ge0}(1+k)x^k=(1-x)^{-2}$ for $|x|<1$, obtained by differentiating the geometric series. For $B=B_{j,s}$ with $s<d_j$, $\lfloor\log E_i\rfloor$ increases by at least $s$ from $a$ to $b$, so $E_a/E_b\le e^{1-s}$. The last block contributes at most $4$. Thus the product in brackets is at most $4\prod_{s\ge1}(3e^{2-2s}+1)<\infty$.

\noindent\emph{Step 3. Sum over $j$.} Put $\varphi_j=P_{n_j}\sqrt{|F|}$ for $1\le j\le J$ and $\varphi_j=0$ for $j\le0$. Fix $j$ and put
\[
 G_0=\sqrt{|P_{n_j}F|},\qquad
 G_s=\left\|P_{n_j}F*\mu_{B_{j,1}}*\cdots*\mu_{B_{j,s}}\right\|_
 {L^2(\T^{B_{j,1}\cup\cdots\cup B_{j,s}})}^{1/2}.
\]
Fix the variables outside the first $s$ blocks. Apply Lemma~\ref{lem:gap} to the input $G$ of the $s$th convolution with $D=\bigcup_{t<s}B_{j,t}$ and $B=B_{j,s}$. Then $u=G_{s-1}$ and $\sqrt{\|T_BG\|_2}=G_s$. Since $\varphi_{j-L_s}$ is independent of the first $s$ blocks, we may take $v=\theta^{s-1}\varphi_{j-L_s}$ in \eqref{eq:one-block}. Taking the $L^2$ norm in the remaining variables gives
\[
\begin{aligned}
 \|(G_s-\theta^s\varphi_{j-L_s})_+\|_2
 &\le\|(G_{s-1}-\theta^{s-1}\varphi_{j-L_s})_+\|_2\\
 &\le\|(G_{s-1}-\theta^{s-1}\varphi_{j-L_{s-1}})_+\|_2
 +\theta^{s-1}\|\varphi_{j-L_{s-1}}-\varphi_{j-L_s}\|_2 .
\end{aligned}
\]
By the submean inequality, $G_0\le\varphi_j$. Since $\varphi_{j-L_{d_j}}=0$, summing over $s$ gives
\[
 \sqrt{\|\mathcal T_jP_{n_j}F\|_2}=G_{d_j}
 \le\sum_{s\ge1}\theta^{s-1}\|\varphi_{j-L_{s-1}}-\varphi_{j-L_s}\|_2 .
\]
Fix $s$. Since the $P_n$ are orthogonal projections onto nested subspaces of $L^2$,
\[
\begin{aligned}
 \sum_{j=1}^J\|\varphi_{j-L_{s-1}}-\varphi_{j-L_s}\|_2^2
 &=\sum_{j=1}^J\left(\|\varphi_{j-L_{s-1}}\|_2^2-\|\varphi_{j-L_s}\|_2^2\right)\\
 &=\sum_{k=J-L_s+1}^{J-L_{s-1}}\|\varphi_k\|_2^2\le s\|F\|_1 .
\end{aligned}
\]
The triangle inequality in $\ell^2$ over $j$ now gives
\begin{equation}\label{eq:block-op}
 \sum_{j=1}^J\|\mathcal T_jP_{n_j}F\|_2
 \le\left(\sum_{s\ge1}\sqrt{s}\,\theta^{s-1}\right)^2\|F\|_1 .
\end{equation}
Since $\theta<1$, the result follows from Step~2, \eqref{eq:split} and $|a_0|\le\|F\|_1$.
\end{proof}

\section{Hardy inequalities for Beurling generalized integer systems}\label{sec:weights}

Let $1<q_1<q_2<\cdots\to\infty$. Put $\mathfrak n_q(\alpha)=\prod_i q_i^{\alpha_i}$, $Q^+(\alpha)=q_{h(\alpha)}$ for $\alpha\ne0$, $Q^+(0)=1$ and $E_q(x)=\prod_{q_i\le x}(1-q_i^{-1})^{-1}$. Here implicit constants may depend on $q$ and $A$.

\begin{corollary}\label{thm:beurling}
For nondecreasing $A:[1,\infty)\to(0,\infty)$, the inequality
\begin{equation}\label{eq:beurling}
 \sum_{\alpha\in\Gamma_+}\frac{|a_\alpha|}{\sqrt{\mathfrak n_q(\alpha)}A(Q^+(\alpha))}
 \le C\norm{F}_1,\qquad F\in H^1(\T^\N),
\end{equation}
holds for some $C$ if and only if $M:=\sup_{x\ge1}E_q(x)/A(x)<\infty$.
\end{corollary}
\begin{proof}
Take $r_i=q_i^{-1/2}$, $A_0=A(1)$ and $A_N=A(q_N)$ for $N\ge1$ in Theorem~\ref{thm:global}. Since $E_N=E_q(q_N)$ for $N\ge1$ and $E_q/A$ is nonincreasing on $[1,q_1)$ and on each $[q_N,q_{N+1})$, we have $M=\sup_{N\ge0}E_N/A_N$.
\end{proof}

If $\sum_{q_i\le x}q_i^{-1}=\kappa\log\log x+O(1)$ for $\kappa\ge0$ and $x\ge2$, Tonelli's theorem gives 
\[
 \sum_i q_i^{-2}=\int_1^\infty\left(\sum_{q_i\le t}q_i^{-1}\right)\frac{\dd t}{t^2}<\infty.
\]
Hence $\log E_q(x)=\sum_{q_i\le x}q_i^{-1}+O(1)$, so the criterion is $A(x)\gtrsim(\log(1+x))^\kappa$ for $x\ge1$.

If the $\log q_i$ are linearly independent over $\mathbb Q$, factorization is unique. Define $\mathscr H_q^1$ as in Definition~\ref{def:bohr} using generalized Dirichlet polynomials. By Kronecker's theorem the lift $\mathfrak n_q(\alpha)^{-s}\mapsto z^\alpha$ maps $\mathscr H_q^1$ isometrically onto $H^1(\T^\N)$ (see \cite[\S3.2]{BKP}). Density and Fatou's lemma reduce \eqref{eq:beurling} to polynomials.

For the ordinary primes, Mertens' product theorem \cite[Ch.~22]{HardyWright} gives $E_q(x)\asymp\log(1+x)$. This yields the following corollary.

\begin{corollary}\label{cor:ordinary}
Let $A:[1,\infty)\to(0,\infty)$ be nondecreasing. The inequality
\[
 \sum_{n\ge1}\frac{|a_n|}{\sqrt n\,A(P^+(n))}\lesssim_A\norm{f}_{\Hone}
\]
holds for all $f(s)=\sum_{n\ge1}a_n n^{-s}\in\Hone$ if and only if $A(x)\gtrsim\log(1+x)$ for $x\ge1$. In particular, we have the strong form of Hardy's inequality
\[
 |a_1|+\sum_{n\ge2}\frac{|a_n|}{\sqrt n\log n}\lesssim\norm{f}_{\Hone},
 \qquad f\in\Hone.
\]
\end{corollary}
\section*{AI Declaration}
The author added this problem to the research plan on November 3, 2026, discussed it with ChatGPT (primarily GPT-6 Astra and GPT-6.2 Astra) over the following month, and had a complete first draft of the proof by December 3. ChatGPT supplied the main ideas of the proof. The author is responsible for organizing and verifying the arguments and takes full responsibility for the paper.


\begin{thebibliography}{99}
\bibitem{Bayart} F. Bayart, \href{https://doi.org/10.1007/s00605-002-0470-7}{\emph{Hardy spaces of Dirichlet series and their composition operators}}, Monatsh. Math. \textbf{136} (2002), 203--236.
\bibitem{MultiplicativeHilbert} O. F. Brevig, K.-M. Perfekt, K. Seip, A. G. Siskakis and D. Vukoti\'c, \href{https://doi.org/10.1016/j.aim.2016.07.019}{\emph{The multiplicative Hilbert matrix}}, Adv. Math. \textbf{302} (2016), 410--432.
\bibitem{BKP} F. Broucke, A. Kouroupis and K.-M. Perfekt, \href{https://doi.org/10.1007/s00208-023-02756-x}{\emph{A note on Bohr's theorem for Beurling integer systems}}, Math. Ann. \textbf{389} (2024), 4319--4333.
\bibitem{Defant} A. Defant, D. Garc\'ia, M. Maestre and P. Sevilla-Peris, \emph{Dirichlet Series and Holomorphic Functions in High Dimensions}, New Mathematical Monographs, 37, Cambridge University Press, Cambridge, 2019.
\bibitem{Duren} P. L. Duren, \emph{Theory of $H^p$ Spaces}, Pure and Applied Mathematics, 38, Academic Press, New York, 1970.
\bibitem{HardyWright} G. H. Hardy and E. M. Wright, \emph{An Introduction to the Theory of Numbers}, sixth ed., Oxford University Press, Oxford, 2008.
\bibitem{Helson} H. Helson, \href{https://doi.org/10.4064/sm176-1-6}{\emph{Hankel forms and sums of random variables}}, Studia Math. \textbf{176} (2006), 85--92.
\bibitem{Markovic} M. Markovi\'c, \href{https://doi.org/10.1016/j.jfa.2015.01.010}{\emph{Sharp inequalities over the unit polydisc}}, J. Funct. Anal. \textbf{268} (2015), 2647--2671.
\bibitem{Mulholland} H. P. Mulholland, \href{https://doi.org/10.1112/plms/s2-29.1.281}{\emph{Some theorems on Dirichlet series with positive coefficients and related integrals}}, Proc. London Math. Soc. (2) \textbf{29} (1929), 281--292.
\bibitem{OrtegaSeip} J. Ortega-Cerd\`a and K. Seip, \href{https://doi.org/10.1007/s11854-012-0038-y}{\emph{A lower bound in Nehari's theorem on the polydisc}}, J. Anal. Math. \textbf{118} (2012), 339--342.
\bibitem{Perfekt} K.-M. Perfekt, A Fej\'er--Riesz inequality for Dirichlet series, preprint, \href{https://arxiv.org/abs/2609.03855v2}{arXiv:2609.03855v2} (2026).
\end{thebibliography}
\end{document}